\documentclass[12pt,reqno]{amsart}
\usepackage[margin=1in]{geometry}
\usepackage{amsmath,amssymb,amsthm}
\usepackage[colorlinks=true,linkcolor=blue,citecolor=blue,urlcolor=blue]{hyperref}
\usepackage{aliascnt}
\usepackage{booktabs,array,longtable}
\usepackage{microtype}
\usepackage{enumitem}
\usepackage{url}

\newtheorem{theorem}{Theorem}[section]
\newaliascnt{lemma}{theorem}
\newtheorem{lemma}[lemma]{Lemma}
\aliascntresetthe{lemma}
\newaliascnt{proposition}{theorem}
\newtheorem{proposition}[proposition]{Proposition}
\aliascntresetthe{proposition}
\newaliascnt{corollary}{theorem}
\newtheorem{corollary}[corollary]{Corollary}
\aliascntresetthe{corollary}
\newaliascnt{remark}{theorem}
\newtheorem{remark}[remark]{Remark}
\aliascntresetthe{remark}
\newaliascnt{definition}{theorem}

\aliascntresetthe{definition}
\theoremstyle{definition}

\newcommand{\F}{\mathbb F}
\newcommand{\C}{\mathbb C}
\newcommand{\Q}{\mathbb Q}
\newcommand{\Z}{\mathbb Z}
\newcommand{\Cay}{\operatorname{Cay}}
\newcommand{\PG}{\operatorname{PG}}

\usepackage{etoolbox}

\makeatletter
\patchcmd{\@setauthors}
  {\MakeUppercase{\authors}}
  {\authors}
  {}{}
\makeatother

\makeatletter
\patchcmd{\@settitle}
  {\uppercasenonmath\@title}
  {}{}{}
\makeatother

\numberwithin{equation}{section}

\allowdisplaybreaks[1]

\title{Nonintegral Cayley graphs with uniform mixing}

\author{
Xiwang Cao\textsuperscript{a}
\qquad
Cheng Yeaw Ku\textsuperscript{b}
}

\thanks{
\textsuperscript{a}
Department of Mathematics, Nanjing University of Aeronautics and Astronautics, Nanjing 210016, China
Email: \texttt{xwcao@nuaa.edu.cn}
}

\thanks{
\textsuperscript{b}
 Division of Mathematical Sciences,
Nanyang Technological University,
Singapore 637371, Singapore.
Email: \texttt{cyku@ntu.edu.sg}
}

\begin{document}
\date{}
\begin{abstract}
We construct simple undirected nonintegral Cayley graphs admitting
instantaneous uniform mixing. For every prime $p\geq5$ and integer
$d\geq3$, there exists such a graph on the elementary abelian group
$\F_p^{2d}$ admitting uniform mixing at time $2\pi/p^2$. These constructions answer the integrality question negatively. Moreover, the transition matrix at a mixing time can have
transcendental eigenvalues, thereby answering the root-of-unity
question negatively.
\end{abstract}


\maketitle
\pagestyle{plain}
\section{Introduction}

Let $X$ be a finite simple undirected graph with adjacency matrix
$A$. Its continuous-time quantum walk has transition matrix
$U(t)=\exp(itA)$. If $X$ has $n$ vertices, we say that $X$ admits
\emph{instantaneous uniform mixing} at time $t$ if
\[
                     |U(t)_{u,v}|^2=\frac1n
                     \qquad(u,v\in V(X)).
\]
Equivalently, $\sqrt n\,U(t)$ is a complex Hadamard matrix.

In her 2013 doctoral thesis, Mullin
\cite[Conjecture~9.1.1]{Mullin}
conjectured that no Cayley graph over $\Z_n^d$ with
$n\geq5$ admits uniform mixing. Godsil and Zhan \cite[Section~12, Question~3]{GZ}
subsequently asked whether a Cayley graph over $\Z_q^d$
admitting uniform mixing must be integral. In particular,
they suggested seeking counterexamples among Cayley graphs
over $\Z_5^d$. Chan \cite[Slide~9]{Chan} posed the same
integrality question in the more general setting of
abelian Cayley graphs. Mullin also conjectured \cite[Conjecture~9.1.2]{Mullin}
that if a graph admits uniform mixing at time $t$,
then $e^{it}$ must be a root of unity. A related but distinct question, formulated explicitly
by Coutinho and Guo \cite[Open Problem~3.1]{CG},
asks whether the eigenvalues of the transition matrix
at a mixing time are necessarily roots of unity.

Our construction disproves Mullin's Conjecture \cite[Conjecture~9.1.1]{Mullin},
answers the integrality questions of Godsil and Zhan
and of Chan negatively, and provides a negative answer
to the root-of-unity question of Coutinho and Guo. Our main result is the following.

\begin{theorem}\label{thm:main}
Let $p\geq5$ be prime and let $d\geq3$ be an integer. There exists a simple undirected Cayley graph on
$\F_p^{2d}$ that admits instantaneous uniform mixing at time
\[
    t_0=\frac{2\pi}{p^2}
\]
and has an irrational adjacency eigenvalue. In particular, the graph is nonintegral.
\end{theorem}

As a consequence of Theorem~\ref{thm:main}, we show that
the transition matrix at the mixing time $t_0$ has a
transcendental eigenvalue, by an application of the
Gelfond--Schneider theorem; see Corollary~\ref{cor:trans}.

Recent work on uniform mixing has focused on cycles,
circulant graphs, and integral abelian Cayley graphs;
see Aw, Cao and Ku \cite{ACK}, Balani \cite{Balani},
Cao \cite{Cao}, Cao and Luo \cite{CL1}, and Cao and
Zhu \cite{CZ}. In a recent preprint, Cao and Luo
\cite[Theorem~1.4]{CL} constructed signed integer-weighted
Cayley graphs with integral spectra admitting uniform mixing
at times that are not rational multiples of $\pi$.
Our result is of a different nature: we construct simple
undirected Cayley graphs with nonintegral spectra admitting
uniform mixing at rational multiples of $\pi$, for which
some transition eigenvalues are transcendental.

\smallskip
\noindent\textbf{Proof strategy.}
Throughout the paper, we identify the elementary abelian group
$G=\F_p^{2d}$ with the direct product $\F_p^d\times\F_p^d$.
We write its elements as $(x,y)$, where $x$ and $y$ belong
to the first and second factors, respectively. 

Our strategy is to construct an integral Cayley graph admitting
uniform mixing and then modify its connection set to introduce
nonintegral eigenvalues while preserving uniform mixing.
The construction has three ingredients.

\begin{itemize}
\item[(a)] First, we consider a family of phase functions with flat Fourier
transforms and show that flatness is preserved under multiplication
by an arbitrary unimodular function of the second variable.
\item[(b)] Second, a finite-field polynomial identity and a projective-line
selection lemma allow us to realize the required phase function
as the spectral phases of a simple integral Cayley graph.
\item[(c)] Finally, adding suitable connections in the second factor introduces
nonintegral eigenvalues without destroying uniform mixing.
\end{itemize}

The flatness mechanism is given in Section~\ref{sec:fourier}.
Section~\ref{sec:projective} gives the selection argument, and
Section~\ref{sec:general} proves the general construction and its
transcendence consequence.

\section{A family of flat phase functions}\label{sec:fourier}

Let $p$ be an odd prime, $G=\F_p^{2d}$, and
$\omega=\exp(2\pi i/p)$. Denote the usual dot product over $\F_p$
by $\langle\cdot,\cdot\rangle$. Thus the characters of $G$ are
$g\mapsto\omega^{\langle w,g\rangle}$ for $w\in G$.

If $S=-S\subseteq G\setminus\{0\}$, the graph $\Cay(G,S)$ has
adjacency eigenvalues
\begin{equation}\label{eq:eigenvalues}
                    \lambda_w=\sum_{s\in S}\omega^{\langle w,s\rangle}
                    \qquad(w\in G).
\end{equation}
They are real by symmetry of $S$. For a vector $z$ indexed by $G$,
use the unnormalized Fourier transform
\[
                    \widehat z(g)=\sum_{w\in G}
                         z(w)\omega^{\langle w,g\rangle}.
\]

By character orthogonality, the normalized characters
$|G|^{-1/2}\chi_w$, where
$\chi_w(g)=\omega^{\langle w,g\rangle}$ for $w\in G$,
form an orthonormal eigenbasis of the adjacency matrix $A$.
Thus the spectral decomposition of $A$ is given by
\[
    A=\sum_{w\in G}\lambda_w E_w,
    \qquad
    E_w=\frac{1}{|G|}\chi_w\chi_w^*.
\]
Consequently, the transition matrix is
\[
    U(t)=e^{itA}
    =\sum_{w\in G}e^{it\lambda_w}E_w.
\]
We refer to $e^{it\lambda_w}$ as the \emph{spectral phases}. Writing $z(w)=e^{it\lambda_w}$, we obtain
\[
    U(t)_{u,v}
    =\frac{1}{|G|}\sum_{w\in G}
        z(w)\omega^{\langle w,u-v\rangle}
    =\frac{1}{|G|}\widehat z(u-v).
\]
Since $u-v$ ranges over all elements of $G$, the uniform mixing
condition $|U(t)_{u,v}|^2=1/|G|$ is equivalent to
\begin{equation}\label{eq:flat}
    |\widehat z(g)|^2=|G|
    \qquad\text{for every }g\in G.
\end{equation}
Thus uniform mixing occurs precisely when the Fourier transform
of the spectral phase function has constant absolute value
$\sqrt{|G|}$. This characterization is well known;
see, for example, \cite[Lemma~24]{GZ}.

We now exploit the decomposition $G=\F_p^d\times\F_p^d$.
Write a character index as $(x,y)$, with $x,y\in\F_p^d$.

\begin{lemma}[Flatness under a one-factor phase modification]
\label{lem:flat}
Let $\pi$ be a permutation of $\F_p^d$ and let
$v:\F_p^d\to\C$ satisfy $|v(y)|=1$ for every $y$.
Then the function
\[
    z(x,y)=\omega^{-x\cdot\pi(y)}v(y)
\]
has a flat Fourier transform, namely,
\[
    |\widehat z(a,b)|=p^d ~\text{for every }(a,b)\in\F_p^d\times\F_p^d.
\]
In particular, $z$ satisfies \eqref{eq:flat}.
\end{lemma}
\begin{proof}
For $(a,b)\in\F_p^d\times\F_p^d$, we have
\begin{align*}
    \widehat z(a,b)
    &=\sum_{y\in\F_p^d}v(y)\omega^{b\cdot y}
      \sum_{x\in\F_p^d}\omega^{x\cdot(a-\pi(y))}\\
    &=p^d v(\pi^{-1}(a))\omega^{b\cdot\pi^{-1}(a)},
\end{align*}
where the last equality follows from character orthogonality.
Indeed, the inner sum vanishes unless $\pi(y)=a$, in which
case it equals $p^d$. Since $\pi$ is a permutation,
there is exactly one such $y$, namely $y=\pi^{-1}(a)$.
As $|v(y)|=1$ for every $y$, we conclude that
\[
    |\widehat z(a,b)|=p^d,
\]
as required.
Consequently $|\widehat z(a,b)|^2=p^{2d}=|G|$, satisfying \eqref{eq:flat}.
\end{proof}

When $v$ takes values among the $p$th roots of unity, this is the
classical Maiorana--McFarland construction for $p$-ary bent functions
(see, for example, \cite{CMP}). The same calculation works for
arbitrary unimodular $v$, which is the feature needed here.

In view of the construction in the next section, it is useful
to choose a permutation $\pi$ for which $x\cdot\pi(y)$ is a
homogeneous polynomial of degree $p-1$.
Throughout the remainder of the paper, we take
\begin{equation}\label{eq:F}
    \pi(y)=(y_1^{p-2},\ldots,y_d^{p-2}),\qquad
    F(x,y)=x\cdot\pi(y)=\sum_{i=1}^d x_i y_i^{p-2}.
\end{equation}
By Fermat's little theorem, the map $a\mapsto a^{p-2}$
is inversion on $\F_p^\times$ and fixes zero.
It is therefore a permutation of $\F_p$, and consequently
$\pi$ is a permutation of $\F_p^d$. Moreover, $F$ is homogeneous of degree $p-1$, which makes
it compatible with the projective-point functions introduced
in Section~\ref{sec:projective}.
Our next objective is to construct a simple integral Cayley
graph whose spectral phases at time $t_0=2\pi/p^2$ are
$\omega^{-F(x,y)}$, up to a common unimodular scalar.

\section{Realizing a phase polynomial by a simple Cayley graph}
\label{sec:projective}

A projective point $[s]$ of $\PG(2d-1,p)$ is the
one-dimensional subspace $\F_p s$, where $s\ne0$.
Its nonzero vectors form the set $\F_p^\times s$.
A projective line is the set of projective points contained in
a two-dimensional vector subspace; it consists of $p+1$ points.

For a projective point $P=[s]$, define the function
\[
                q_P(w)=\langle w,s\rangle^{p-1}
                \quad(w\in G),
\]
with values in $\F_p$. This is well-defined: replacing $s$ by a
nonzero scalar multiple does not change $q_P$. Indeed, replacing \(s\) by \(cs\), where \(c\ne0\), gives
\[
\langle w,cs\rangle^{p-1}
=c^{p-1}\langle w,s\rangle^{p-1}
=q_P(w).
\]
By Fermat's little theorem, $q_P(w)$ is either $0$ or $1$,
according as $\langle w,s\rangle$ is zero or nonzero. In other words, \(q_P(w)\) is the indicator of nonorthogonality between \(w\) and \(s\). In fact, we can say that a projective point \(P\) is orthogonal to \(w\), independently of the choice of representative \(s\). Thus summing \(q_P(w)\) over a collection of projective points allows us to count how many of those points are not orthogonal to \(w\), modulo \(p\).

\subsection{Projective points and adjacency eigenvalues}

For a set $T$ of projective points, put
\begin{equation}\label{eq:S0}
             S_0(T)=\bigcup_{P=[s]\in T}\F_p^\times s,
             \qquad
             Q_T(w)=\sum_{P\in T}q_P(w)\in\F_p .
\end{equation}
Since distinct one-dimensional subspaces intersect only at
the zero vector, the union defining $S_0(T)$ is disjoint.
Moreover, $0\notin S_0(T)$ and $S_0(T)$ is closed under
negation. Thus $\Cay(G,S_0(T))$ is a simple undirected graph
of valency $(p-1)|T|$.
The function $Q_T(w)$ counts, modulo $p$, the number of
projective points in $T$ that are not orthogonal to $w$.
Its spectrum has the following convenient expression.

\begin{lemma}\label{lem:realize}
Let $r=|T|$, and let $N_T(w)$ count the points $P\in T$
with $q_P(w)=1$. The eigenvalues of $\Cay(G,S_0(T))$ are
\[
                      \lambda_w^{(0)}=(p-1)r-pN_T(w).
\]
In particular, this graph is integral, and at $t_0=2\pi/p^2$,
\begin{equation}\label{eq:phase}
               \exp(it_0\lambda_w^{(0)})
                    =\gamma\omega^{-Q_T(w)},\qquad
               \gamma=\exp(it_0(p-1)r).
\end{equation}
\end{lemma}
\begin{proof}
By \eqref{eq:eigenvalues} and the definition of $S_0(T)$,
we have
\[
    \lambda_w^{(0)}
    =\sum_{P=[s]\in T}
       \sum_{a\in\F_p^\times}\omega^{a\langle w,s\rangle}.
\]
If $q_P(w)=0$, then $\langle w,s\rangle=0$ and the inner
sum equals $p-1$. Otherwise, $\langle w,s\rangle\neq 0$,
and by character orthogonality,
\[
    \sum_{a\in\F_p^\times}\omega^{a\langle w,s\rangle}
    =\sum_{a\in\F_p}\omega^{a\langle w,s\rangle}-1
    =-1.
\]
By the definition of $N_T(w)$, exactly $N_T(w)$ projective
points contribute $-1$, while the remaining $r-N_T(w)$
points contribute $p-1$. Hence
\begin{align*}
    \lambda_w^{(0)}
    &=(p-1)(r-N_T(w))-N_T(w)\\
    &=(p-1)r-pN_T(w).
\end{align*}
In particular, all adjacency eigenvalues are integers.

At time $t_0=2\pi/p^2$, we obtain
\[
    \exp(it_0\lambda_w^{(0)})
    =\exp(it_0 (p-1)r) \exp (it_0(-pN_{T}(w)) = \exp(it_0(p-1)r)\omega^{-N_T(w)}.
\]
Since $N_T(w)\equiv Q_T(w)\pmod p$ and $\omega^p=1$,
this simplifies to
\[
    \exp(it_0\lambda_w^{(0)})
    =\gamma\omega^{-Q_T(w)},
\]
where $\gamma=\exp(it_0(p-1)r)$, completing the proof.
\end{proof}

\subsection{A weighted polynomial identity}

In view of Lemma~\ref{lem:realize}, our objective is to find
a set $T$ of projective points such that
\[
    Q_T(w)=\sum_{P\in T}q_P(w)=F(w)
    \qquad\text{for every }w\in G,
\]
where
\[ F(x,y)=\sum_{i=1}^d x_i y_i^{p-2}. \]
The first step is to express \(F\) as a weighted sum of projective-point functions. We will eliminate the weights in Section 3.3.

Recall that $G=\F_p^d\times\F_p^d$.
Let $e_1,\ldots,e_d$ be the standard basis vectors of
the first factor $\F_p^d\times\{0\}$, and let
$f_1,\ldots,f_d$ be the standard basis vectors of
the second factor $\{0\}\times\F_p^d$.
Thus, for $w=(x,y)\in G$, we have
\[
    \langle w,e_i\rangle=x_i,\qquad
    \langle w,f_i\rangle=y_i.
\]

\begin{lemma}\label{lem:poly}
For every $X,Y\in\F_p$,
\begin{equation}\label{eq:poly}
                    XY^{p-2}
                      =\sum_{c\in\F_p^\times}c(X+cY)^{p-1}.
\end{equation}
Hence if $P_{i,c}=[e_i+cf_i]$, then
\begin{equation}\label{eq:weighted}
                   F(w)=\sum_{i=1}^d\sum_{c=1}^{p-1}c\,q_{P_{i,c}}(w)
                   \qquad(w=(x,y)\in G).
\end{equation}
\end{lemma}
\begin{proof}
Expand the right side of \eqref{eq:poly} by the binomial theorem.
The coefficient of $X^{p-1-k}Y^k$ is
\[
            \binom{p-1}{k}\sum_{c\in\F_p^\times}c^{k+1}.
\]
By the standard finite-field identity, 
\[
\sum_{c\in\mathbb F_p^\times}c^m
=
\begin{cases}
-1,&p-1\mid m,\\
0,&p-1\nmid m.
\end{cases}
\]
Since \(k\) ranges from \(0\) to \(p-1\), the only surviving term is the one satisfying
\[
k+1=p-1,
\]
namely \(k=p-2\). This proves \eqref{eq:poly}.

For \(w=(x,y)\), we have
\[
\langle w,e_i+cf_i\rangle=x_i+cy_i.
\]
Hence
\[
q_{P_{i,c}}(w)=(x_i+cy_i)^{p-1}.
\]
Applying our polynomial identity with \(X=x_i\) and \(Y=y_i\) gives
\[
x_i y_i^{p-2}
=\sum_{c=1}^{p-1}c\,q_{P_{i,c}}(w).
\]
Summing over \(i\), we obtain
\[
F(w)=\sum_{i=1}^d\sum_{c=1}^{p-1}
c\,q_{P_{i,c}}(w),
\]
proving \eqref{eq:weighted}.
\end{proof}

\subsection{Eliminating weights by a projective-line selection}

Our objective is to find a set \(T\) of distinct projective points satisfying
\[
F(w)=\sum_{P\in T}q_P(w).
\]
We need to replace every weighted term \(c\,q_P\) in \eqref{eq:weighted} by an unweighted sum of functions associated with distinct projective points.

We shall require the following elementary fact in finite projective geometry. A short proof is included for completeness.
\begin{lemma}[Projective-line identity]\label{lem:line}
For every projective line $\ell$,
\[
                     \sum_{P\in\ell}q_P=0
                     \quad\text{as a function on }G.
\]
Consequently, for every point $P_0\in\ell$,
\begin{equation}\label{eq:line}
                       \sum_{P\in\ell\setminus\{P_0\}}q_P=-q_{P_0}.
\end{equation}
\end{lemma}
\begin{proof}
Let $W$ be the two-dimensional vector subspace corresponding
to the projective line $\ell$.
Fix $w\in G$ and consider the linear functional
\[
    L_w:W\longrightarrow\F_p,\qquad
    s\longmapsto\langle w,s\rangle.
\]
There are two cases.

\smallskip
\noindent
\textit{Case 1: $L_w$ is identically zero.}
Every projective point on $\ell$ is orthogonal to $w$.
Hence $q_P(w)=0$ for every $P\in\ell$, and therefore
\[
    \sum_{P\in\ell}q_P(w)=0.
\]

\smallskip
\noindent
\textit{Case 2: $L_w$ is nonzero.}
By the rank--nullity theorem,
\[
    \dim\ker L_w=2-1=1.
\]
Thus $\ker L_w$ corresponds to exactly one projective point
on $\ell$. Consequently, exactly one projective point
contributes zero, while the remaining $p$ points contribute
one each. Therefore,
\[
    \sum_{P\in\ell}q_P(w)=p=0
    \qquad\text{in }\F_p.
\]

In both cases, the desired identity holds.
The second assertion follows by separating the term
corresponding to $P_0$ from the sum.
\end{proof}

Our objective is to find a set $T$ of projective points satisfying
\[
    Q_T=F
    \qquad\text{and}\qquad
    T\cap\mathcal Y=\varnothing,
\]
where $\mathcal Y$ denotes the set of projective points
contained in the second vector factor
\[
    Y_0=\{0\}\times\F_p^d.
\]
The second condition is an additional requirement ensuring that
the connection set $S_0(T)$ is disjoint from $Y_0$.
This will allow us to add new connections in $Y_0$ without
destroying uniform mixing, as we shall see in
Section~\ref{sec:general}.

\begin{proposition}[Disjoint realization]\label{prop:select}
Let $p\ge5$ and $d\ge3$. There exists a set $T$ of projective
points such that
\[
                       T\cap\mathcal Y=\varnothing,
                       \qquad Q_T=F.
\]
One can choose $|T|=dp^2(p-1)/2$.
\end{proposition}

\begin{proof}
Let
\[
    \mathcal P=\{P_{i,c}:1\leq i\leq d,\ 1\leq c\leq p-1\}.
\]
These are $d(p-1)$ distinct projective points, all outside
$\mathcal Y$.

For each base point $P_{i,c}$, we wish to choose $p-c$
projective lines through it. Removing the base point from
each such line gives a replacement block of size $p$.
The total number of required replacement blocks is
\[
    B=d\sum_{c=1}^{p-1}(p-c)
      =\frac{dp(p-1)}{2}.
\]

List the base points, with repetitions, as
$P^{(1)},\ldots,P^{(B)}$, where each $P_{i,c}$ appears
exactly $p-c$ times.
For each $j$, we seek a projective line $\ell_j$
through $P^{(j)}$ and define the replacement block
\[
    B_j=\ell_j\setminus\{P^{(j)}\}.
\]
We require the blocks $B_1,\ldots,B_B$ to be pairwise
disjoint and to avoid $\mathcal P\cup\mathcal Y$.
We shall construct them inductively.

Suppose that $B_1,\ldots,B_{j-1}$ have already been
constructed. Define the set of forbidden points by
\[
    D_j=\mathcal P\cup\mathcal Y
        \cup\bigcup_{k=1}^{j-1}B_k.
\]
Since each replacement block contains $p$ points, we have
\[
    |D_j|
    \leq d(p-1)+\frac{p^d-1}{p-1}+p(j-1)
    \leq C_d,
\]
where
\[
    C_d=d(p-1)+\frac{p^d-1}{p-1}+pB.
\]

We now count the projective lines through $P^{(j)}$.
Any two distinct lines through $P^{(j)}$ intersect only
at $P^{(j)}$, and every other projective point lies on
a unique line through $P^{(j)}$.
Since each such line contains exactly $p$ points other
than $P^{(j)}$, the number of lines through $P^{(j)}$ is
\[
    L_d=\frac{1}{p}
    \left(\frac{p^{2d}-1}{p-1}-1\right)
    =\frac{p^{2d-1}-1}{p-1}.
\]

Each forbidden point other than $P^{(j)}$ rules out
exactly one line through $P^{(j)}$.
Thus, if $L_d>C_d$, there exists a line $\ell_j$
through $P^{(j)}$ containing no forbidden point
other than $P^{(j)}$ itself.

We verify that $L_d>C_d$ for all $p\geq5$ and $d\geq3$.
For $d=3$,
\[
    C_3=3(p-1)+(p^2+p+1)+\frac{3p^2(p-1)}{2}
    <2p^3<p^4\leq L_3.
\]
Moreover,
\[
    L_{d+1}=p^2L_d+p+1>p^2L_d,
\]
whereas
\[
    C_{d+1}\leq(p+1)C_d.
\]
Since $p^2>p+1$, the desired inequality follows by
induction on $d$.

Consequently, an admissible line $\ell_j$ exists at
every step. The corresponding replacement block
\[
    B_j=\ell_j\setminus\{P^{(j)}\}
\]
is disjoint from $D_j$. Continuing inductively, we obtain
all $B$ replacement blocks.

Finally, define
\[
    T=\bigcup_{j=1}^{B}B_j.
\]
By construction, these blocks are pairwise disjoint and
avoid $\mathcal Y$. In particular,
\[
    T\cap\mathcal Y=\varnothing,\qquad
    |T|=pB=\frac{dp^2(p-1)}{2}.
\]

By Lemma~\ref{lem:line},
\[
    \sum_{P\in B_j}q_P=-q_{P^{(j)}}.
\]
Therefore, using the disjointness of the replacement blocks,
we obtain
\begin{align*}
    Q_T
    &=\sum_{P\in T}q_P =\sum_{j=1}^{B}\sum_{P\in B_j}q_P =-\sum_{j=1}^{B}q_{P^{(j)}} ~~~~(\text{by}~~ \eqref{eq:line})\\
    &=-\sum_{i=1}^{d}\sum_{c=1}^{p-1}
          (p-c)q_{P_{i,c}} =\sum_{i=1}^{d}\sum_{c=1}^{p-1}
          c\,q_{P_{i,c}}\\
    &=F,
\end{align*}
where the last equality follows from \eqref{eq:weighted}.
This completes the proof.
\end{proof}

\section{The construction and its consequences}\label{sec:general}

In the preceding section, we constructed a set $T$ of
projective points satisfying $Q_T=F$ and
$T\cap\mathcal Y=\varnothing$.
By Lemmas~\ref{lem:realize} and~\ref{lem:flat},
the resulting integral Cayley graph $\Cay(G,S_0(T))$
admits uniform mixing at time $t_0=2\pi/p^2$.

Our goal in this section is to modify this graph so that
it becomes nonintegral while preserving uniform mixing
at the same time.
The key observation is that adding connections from
the second vector factor $Y_0$ changes the adjacency
eigenvalues by a function depending only on $y$.
At the level of spectral phases, this corresponds to
multiplication by a unimodular function of $y$,
which preserves Fourier flatness by Lemma~\ref{lem:flat}.

We first establish this perturbation property and then
use it to construct nonintegral Cayley graphs admitting
uniform mixing.

\begin{theorem}[Perturbation family]\label{thm:perturb}
For every prime $p\ge5$ and $d\ge3$ there is a symmetric
connection set $S_0\subseteq G\setminus Y_0$ such that
$\Cay(G,S_0)$ is integral and, for every symmetric set
$R\subseteq Y_0\setminus\{0\}$, the simple undirected graph
$\Cay(G,S_0\cup R)$ admits uniform mixing at $t_0=2\pi/p^2$.
\end{theorem}
\begin{proof}
Choose $T$ as in Proposition~\ref{prop:select} and use
$S_0=S_0(T)$. Since $T\cap\mathcal Y=\varnothing$, the
connection set $S_0$ is disjoint from $Y_0$.
Lemma~\ref{lem:realize} shows that the graph is integral, and
its spectral phases at $t_0$ are $\gamma\omega^{-F(x,y)}$.

Write $R=\{(0,r):r\in R'\}$, where $R'=-R'$ is a subset
of $\F_p^d\setminus\{0\}$. The contribution of $R$ to the
adjacency eigenvalue indexed by $(x,y)$ is
\[
                       \mu(y)=\sum_{r\in R'}\omega^{y\cdot r}.
\]
It is real and depends only on $y$. Because $S_0$ and $R$
are disjoint, their eigenvalues add. The phases for the union
are therefore
\[
              \gamma\omega^{-F(x,y)}v(y),
              \qquad v(y)=\exp(it_0\mu(y)).
\]
Here $|\gamma|=|v(y)|=1$. Lemma~\ref{lem:flat} proves uniform
mixing at $t_0$.
\end{proof}

\begin{proof}[Proof of the general assertion in Theorem~\ref{thm:main}]
Use Theorem~\ref{thm:perturb} with $R=\{f_1,-f_1\}$. Recall that \(f_1\) is the first standard basis vector of the second vector factor \(Y_0\). Since \(R=-R\), adding these two connection vectors preserves the undirectedness of the graph. By Theorem~\ref{thm:perturb}, uniform mixing is also preserved. It remains only to prove that the new graph is nonintegral.

For \(w=(x,y)\), we have
\[
\begin{aligned}
\mu(y)
&=\omega^{\langle w,f_1\rangle}
  +\omega^{-\langle w,f_1\rangle}\\
&=\omega^{y_1}+\omega^{-y_1}\\
&=2\cos\left(\frac{2\pi y_1}{p}\right).
\end{aligned}
\]

Since the adjacency eigenvalues are indexed by all vectors $w=(x,y)\in\mathbb F_p^d\times\mathbb F_p^d$, it suffices to show that $\lambda_{w}$ is irrational for some $w$. Take $w=(x,y)$ where
\[
x=(0,\ldots,0),
\qquad
y = (1,0,\ldots,0).
\]
Then $\mu(y)=2\cos(2\pi/p) = \omega+\omega^{-1}$.

We claim that $\mu(y)=\omega+\omega^{-1}$
is irrational. Indeed, if
$\alpha=\omega+\omega^{-1}\in\Q$, then $\omega$ satisfies
the quadratic polynomial
\[
    X^2-\alpha X+1.
\]
This contradicts the fact that the minimal polynomial of
$\omega$ over $\Q$ is the cyclotomic polynomial
of degree $p-1>2$.

Since the eigenvalue contributed by $S_0$ is the integer $\lambda_w^{(0)}$,
the resulting graph has an irrational adjacency eigenvalue $\lambda_{w} = \lambda_w^{(0)} + \omega + \omega^{-1}$, and is therefore nonintegral.

\end{proof}

\begin{remark}
The choice in Proposition~\ref{prop:select} gives
$|S_0|=(p-1)|T|=dp^2(p-1)^2/2$. Thus the nonintegral graph
just constructed has valency $dp^2(p-1)^2/2+2$.
No separate connectivity assumption is needed: a disconnected graph
cannot mix uniformly, since its transition matrix has zero
entries between different components.
\end{remark}

Theorem~\ref{thm:main} gives a negative answer to the integrality question and the root-of-unity question mentioned in the introduction. In fact, we obtain the following stronger conclusion about the transition eigenvalues.

\begin{corollary}\label{cor:trans}
There exists a simple undirected Cayley graph admitting
uniform mixing at a time when its transition matrix $U(t)$ has
an eigenvalue that is not a root of unity. In fact, such a transition eigenvalue is transcendental.
\end{corollary}

\begin{proof}
Let $X$ be a nonintegral Cayley graph constructed in
the proof of Theorem~\ref{thm:main}, and let $\lambda$
be an irrational adjacency eigenvalue of $X$.
Since the adjacency matrix has integer entries,
$\lambda$ is algebraic.

At the mixing time $t_0=2\pi/p^2$, the corresponding
transition eigenvalue is
\[
    \beta=\exp(2\pi i\lambda/p^2).
\]
Suppose that $\beta$ is a root of unity. Then there
exists a positive integer $m$ such that $\beta^m=1$,
which implies that
\[
    \frac{m\lambda}{p^2}\in\Z.
\]
This contradicts the irrationality of $\lambda$.

More strongly, $\beta$ is a value of $\alpha^\lambda$,
where $\alpha=\exp(2\pi i/p^2)$ is an algebraic number
different from $0$ and $1$, and we take $2\pi i/p^2$
as a logarithm of $\alpha$.
Since $\lambda$ is algebraic and irrational, the
Gelfond--Schneider theorem implies that $\beta$ is
transcendental (cf. \cite[Theorems~3.3--3.4]{GMR}).
\end{proof}

\medskip\noindent
\section{Acknowledgements}
The authors acknowledge the use of ChatGPT in exploring mathematical ideas,
developing proof strategies and improving the exposition. The authors take full responsibility
for the results presented in this paper.


\begin{thebibliography}{99}
\bibitem{ACK}
W.~C. Aw, X.~Cao and C.~Y. Ku,
\emph{Constrained cyclic roots of prime-power length and uniform mixing}, Preprint (2026). \href{https://arxiv.org/abs/2612.36095}{arXiv:2612.36095}.

\bibitem{Balani}
R.~Balani,
\emph{Uniform mixing of continuous-time quantum walks on cycles
and Schanuel's conjecture}, Preprint (2026). \href{https://arxiv.org/abs/2612.33602}{arXiv:2612.33602}.

\bibitem{Cao}
X.~Cao, \emph{Uniform mixing on integral abelian Cayley graphs}, Preprint (2025). \href{https://arxiv.org/html/1911.07495v9}{arXiv:1911.07495}.

\bibitem{CL1}
X.~Cao and G.~Luo,
\emph{Instantaneous uniform mixing on circulant graphs}, Preprint (2026). \href{https://arxiv.org/abs/2612.38598}{arXiv:2612.38598}.

\bibitem{CL}
X.~Cao and G.~Luo,
\emph{Uniform mixing and the root-of-unity conjecture on Cayley graphs}, Preprint (2026). \href{https://arxiv.org/abs/2612.46170}{arXiv:2612.46170}.

\bibitem{CZ}
X.~Cao and C.~Zhu,
\emph{Uniform mixing and $\varepsilon$-uniform mixing on cycles}, Preprint (2026). \href{https://arxiv.org/abs/2607.04207}{arXiv:2607.04207}.




\bibitem{Chan}
A. Chan, \emph{Instantaneous Uniform Mixing: Open Problems in
Algebraic Graph Theory}, workshop slides, May 3, 2021, p.~9.
\href{https://www.math.uwaterloo.ca/~cgodsil/quagmire/may21workshop/slides/ada_chan.pdf}{Slides}.

\bibitem{CMP}
A. \c{C}e\c{s}melio\u{g}lu, W. Meidl and A. Pott,
Generalized Maiorana--McFarland class and normality of $p$-ary
bent functions, \emph{Finite Fields Appl.} \textbf{24} (2013),
105--117.
\href{https://doi.org/10.1016/j.ffa.2013.06.001}{doi:10.1016/j.ffa.2013.06.001}.

\bibitem{CG}
G. Coutinho and K. Guo,
Selected open problems in continuous-time quantum walks,
\emph{Special Matrices} \textbf{12} (2024), Article 20240025.
\href{https://doi.org/10.1515/spma-2024-0025}{doi:10.1515/spma-2024-0025}.

\bibitem{GMR}
C. Godsil, N. Mullin and A. Roy,
Uniform mixing and association schemes,
\emph{Electron. J. Combin.} \textbf{24} (2017), Paper P3.22.
\href{https://doi.org/10.37236/4745}{doi:10.37236/4745}.

\bibitem{GZ}
C. Godsil and H. Zhan,
Uniform mixing on Cayley graphs,
\emph{Electron. J. Combin.} \textbf{24} (2017), Paper P3.20.
\href{https://doi.org/10.37236/6855}{doi:10.37236/6855}.


\bibitem{Mullin}
N.~E.~Mullin,
\emph{Uniform Mixing of Quantum Walks and Association Schemes},
Ph.D. thesis, University of Waterloo, 2013.

\end{thebibliography}
\end{document}